\documentclass[10pt]{amsart}

\usepackage{amsmath,amssymb,amsthm,mathtools}
\usepackage{hyperref}
\usepackage{tikz}
\usepackage{float}
\usepackage{comment}
\usepackage{listings}
\usetikzlibrary{arrows.meta,calc}

\tikzset{
    triple/.style={
        double,
        double distance=2pt,
        line width=0.4pt
    }
}

\theoremstyle{plain}
\newtheorem{lemma}{Lemma}[section]
\newtheorem{corollary}[lemma]{Corollary}
\newtheorem{proposition}[lemma]{Proposition}
\newtheorem{theorem}[lemma]{Theorem}

\theoremstyle{definition}
\newtheorem{example}[lemma]{Example}
\newtheorem{remark}[lemma]{Remark}
\newtheorem{definition}[lemma]{Definition}

\newcommand{\Z}{\mathbb Z}
\newcommand{\Zp}{\mathbb Z_{\ge 0}}

\title[The unimodular degree and the $w$-index]{The unimodular degree and the $w$-index of a Kac--Moody root system}
\author{Edward Richmond}
\address{Department of Mathematics, Oklahoma State University, Stillwater, OK 74078, USA}
\email{edward.richmond@okstate.edu}
\urladdr{https://math.okstate.edu/people/erichmond/}
\author{Kirill Zainoulline}
\address{Department of Mathematics and Statistics, University of Ottawa,\newline
150 Louis-Pasteur, Ottawa, ON K1N 6N5, Canada}
\email{kirill@uottawa.ca}
\urladdr{https://kirillmath.ca}


\begin{document}

\begin{abstract}
We extend the unimodular degree, a combinatorial analogue of the
\emph{canonical dimension}, to arbitrary generalized Cartan matrices and
prove that it is always finite.
For each element $w$ of the Weyl group we introduce a $w$-index, which in
finite type recovers the Grothendieck \emph{torsion index} when $w$ is the
longest element.
Using the $1$-chain and $2$-chain methods, previously developed for finite
root systems, we obtain explicit lower bounds for the unimodular degree in
all affine types.
We also obtain modular upper bounds in terms of the top degree of the
associated coinvariant algebra over $\mathbb{F}_p$; these extend the
finite-type bounds given by canonical $p$-dimensions.
In rank two we compute the unimodular degree and express every $w$-index
as a product of dihedral polynomials and a power of the gcd of the
off-diagonal Cartan entries.
\end{abstract}

\maketitle

\section*{Introduction}

The goal of the present paper is to extend combinatorial analogues of two celebrated geometric invariants of a split simple simply connected linear algebraic group $G$ to the Kac--Moody setting: the canonical dimension $\operatorname{cd}(G)$ and the Grothendieck torsion index $t(G)$.

Recall that the canonical dimension of $G$ measures the birational complexity of versal $G$-flag varieties.
It was introduced by Berhuy and Reichstein in \cite{BR05} and later developed by Karpenko \cite{Ka10} into an important tool for studying twisted flag varieties and representations of $G$.
The geometric ideas of~\cite{Ka06} give rise to several natural bounds for the canonical dimension. The best of these bounds, which is optimal in many cases, was studied in a recent paper by the second author \cite{Za23} and is called the \emph{unimodular degree} $\operatorname{ud}(C)$ of a root system $\Sigma$ with Cartan matrix $C$. By definition, it depends only on the combinatorics of the root system $\Sigma$ associated with $G$ and can be viewed as a natural combinatorial analogue of $\operatorname{cd}(G)$.

In the present paper we extend this definition to arbitrary generalized Cartan matrices in the sense of Kac \cite{Kac}.
On the one hand, we show that for every prime \(p\) the top polynomial
degree \(m_p(C)\) of the mod-\(p\) image of the characteristic map is a
finite upper bound for \(\operatorname{ud}(C)\)
(Theorem~\ref{thm:finiteness}).
On the other hand, we extend the \(1\)-chain and \(2\)-chain methods of
\cite{Za23} (Theorems~\ref{thm:one-chain} and~\ref{thm:2-chain}) to obtain explicit lower bounds for all affine root systems.

The second geometric invariant, the Grothendieck torsion index \cite{Grothendieck}, measures the complexity of the algebraic cycles associated with $G$, including torsion in Chow groups.
It has been studied extensively for decades; see, for example, Totaro's computations for spinor groups in \cite{To05}. In the present paper, we introduce a relative version, the $w$-index, which is well-defined for any infinite root system and is used to compute unimodular degrees.
In the finite case, taking $w=w_0$, the element of maximal length, recovers the classical torsion index $t(G)$.
We establish a divisibility property for these indices along the right weak order (Lemma~\ref{lem:divis}) and compute them in all dihedral cases (Theorem~\ref{thm:imath-exact}).

The paper is organized as follows.
Section~\ref{sec:preliminaries} recalls the conventions for roots, generalized Cartan matrices, and divided-difference operators.
In Section~\ref{sec:unimodular-degree}, we define the unimodular degree and the $w$-index, establish divisibility along the right weak order and downward propagation of unimodular pairs, and prove finiteness using coinvariant algebras over finite fields.
Section~\ref{subsec:rank-two-imath} determines the unimodular degree and all $w$-indices in rank $2$, expressing the latter through recursively defined dihedral polynomials.
In Section~\ref{sec:chain-methods}, we extend the $1$-chain and $2$-chain methods of \cite{Za23} using both combinatorial and geometric approaches.
Section~\ref{sec:lower-bounds} applies these methods to obtain explicit lower bounds in finite and affine types, recalling and refining the finite-type computations of \cite{Za23} and providing chain constructions for all untwisted and twisted affine Cartan matrices.
Section~\ref{sec:modular-tables} compares these bounds with the modular upper bounds. 

\subsection*{Acknowledgments}
The first author was supported by a grant from the Simons Foundation 941273. The second author was supported by NSERC Discovery grant RGPIN-2022-03060.

\subsection*{AI disclosure}
All definitions, concepts, and ideas written in this paper are those of the authors.  

Many of the computations were carried out and refined with the assistance of AI tools (Claude Opus 5.5 and GPT-6.2 Astra).  In particular, the calculations of the $w$-index in the dihedral case in Section \ref{subsec:rank-two-w-index} were carried out using AI.  Most of the calculations for the affine cases in sections~\ref{sec:lower-bounds}  and \ref{sec:modular-tables} also used AI.

Some of the proofs were  assisted by AI.  The combinatorial proof of Theorem \ref{thm:2-chain} on 2-chains was given by Claude Fable 5.2 and verified by the authors.  AI (Claude Opus 5.5) also suggested shorter proofs of some results in Section \ref{subsec:rank-two-w-index} using results from \cite{Ki14}.  These suggestions were adopted.

\section{Preliminaries}
\label{sec:preliminaries}

\subsection{Roots and generalized Cartan matrices}

In the present paper we follow Kac's conventions \cite{Kac} concerning roots and coroots.
Namely, let \(C=(c_{i,j})\) be a complex \(n\times n\) matrix
of rank \(\rho\), and consider a realization
$
(\mathfrak h,\Pi,\Pi^\vee)$,
where \(\mathfrak h\) is a complex vector space and
\[
\Pi=\{\alpha_1,\ldots,\alpha_n\}\subset \mathfrak h^*,
\qquad
\Pi^\vee=\{\alpha_1^\vee,\ldots,\alpha_n^\vee\}\subset \mathfrak h
\]
are indexed subsets satisfying the following three conditions:
(i) both \(\Pi\) and \(\Pi^\vee\) are linearly independent;
(ii) \(\langle \alpha_j,\alpha_i^\vee\rangle=c_{i,j}\) for \(i,j=1,\ldots,n\);
and (iii) \(n-\rho=\dim\mathfrak h-n\).
The subset \(\Pi\) is called the \emph{root basis}, and \(\Pi^\vee\) the
\emph{coroot basis}. The elements of \(\Pi\) (respectively, \(\Pi^\vee\))
are called \emph{simple roots} (respectively, \emph{simple coroots}). We set
\[
\Lambda=\sum_{i=1}^n\Z\alpha_i,
\qquad
\Lambda_+=\sum_{i=1}^n\Zp\alpha_i.
\]

Let \(\Sigma\subset\Lambda\setminus\{0\}\) denote the root system associated
with \(C\) and its realization, as in \cite{Kac}. It decomposes as a disjoint
union \(\Sigma=\Sigma_+\sqcup\Sigma_-\)
of positive roots \((\alpha\in\Lambda_+)\) and negative roots, with
\(\Sigma_-=-\Sigma_+\).

Consider the operators
\[
s_i:\mathfrak h^*\longrightarrow\mathfrak h^*,
\qquad
s_i(f):=f-\langle f,\alpha_i^\vee\rangle\alpha_i.
\]
In these conventions \(s_i(\alpha_j)=\alpha_j-c_{i,j}\alpha_i\). Bourbaki uses the transpose of \(C\).

\begin{definition}
The $n\times n$ matrix \(C\) is called a \emph{generalized Cartan matrix} if it satisfies:
(C1) \(c_{i,i}=2\) for \(i=1,\ldots,n\);
(C2) \(c_{i,j}\) is a nonpositive integer for \(i\ne j\);
and (C3) \(c_{i,j}=0\) if and only if \(c_{j,i}=0\).
\end{definition}
The Weyl group \(W=W(C)\)  generated by the fundamental reflections \(s_i\) preserves
the root system \(\Sigma\). It is the Coxeter group
\[
W(C)
=
\left\langle
s_1,\ldots,s_n
\ \middle|\
s_i^2=1,\ (s_is_j)^{m_{i,j}}=1\ \text{for }i\ne j
\right\rangle,
\]
where the Coxeter exponents \(m_{i,j}\) are given by
\[
\begin{array}{c|ccccc}
c_{i,j}c_{j,i} & 0 & 1 & 2 & 3 & \ge 4\\ \hline
m_{i,j} & 2 & 3 & 4 & 6 & \infty.
\end{array}
\]
Here \((s_is_j)^\infty=1\) is understood as imposing no relation.

\subsection{Divided-difference operators}\label{ss:divided-diff}

Let \(C=(c_{i,j})\) be a generalized Cartan matrix and let
\(S=\Z[x_1,\ldots,x_n]\).
The variables \(x_i\) play the role of fundamental weights;
no choice of an integral weight lattice is required.

For weights with integral simple-coroot pairings, restriction to the simple coroots gives
\[
\pi(\lambda)=\sum_j\langle\lambda,\alpha_j^\vee\rangle x_j,
\qquad
\pi(\alpha_i)=\sum_j c_{j,i}x_j.
\]
The reflection acts on \(S\) by \(s_i(x_j)=x_j-\delta_{i,j}\pi(\alpha_i)\).
Its BGG--Demazure divided-difference operator is
\[
\partial_i:S\longrightarrow S\quad\text{ by} \quad
\partial_i(f)
=
\frac{f-s_i(f)}{\pi(\alpha_i)}.
\]
Since \(s_i(f)\equiv f\pmod{\pi(\alpha_i)}\), this operator preserves \(S\).

The operator \(\partial_i\) lowers degree by one and satisfies
\(\partial_i(x_j)=\delta_{i,j}\).
It also satisfies the twisted Leibniz rule
\[
\partial_i(fg)
=
\partial_i(f)g+s_i(f)\partial_i(g),
\ \text{for}\ f,g\in S.
\]

For a real root \(\alpha=w(\alpha_i)\), set
\[
\partial_\alpha(f):=w\partial_iw^{-1}(f)
=
\frac{f-s_\alpha(f)}{\pi(\alpha)}.
\]
This operator lowers degree by one and satisfies
\(\partial_{-\alpha}=-\partial_\alpha\).
If \(w\in W\) has a reduced expression
\(w=s_{i_1}\cdots s_{i_\ell}\), where \(\ell=\ell(w)\),
we set \(\partial_w:=\partial_{i_1}\cdots\partial_{i_\ell}\),
where the product denotes the usual composition of operators.

The BGG--Demazure operators \(\partial_i\) satisfy the nil-Coxeter
relations \(\partial_i^2=0\) and
\[
\underbrace{\partial_i\partial_j\partial_i\cdots}_{m_{i,j}\text{ factors}}
=
\underbrace{\partial_j\partial_i\partial_j\cdots}_{m_{i,j}\text{ factors}},
\qquad 1\le i<j\le n,
\]
for finite \(m_{i,j}\). Thus \(\partial_w\) is independent of the reduced
expression, and the \(\partial_i\) generate the associated nil-Coxeter ring (see \cite[Chapter~II]{Kumar} or \cite{KostantKumar}).

\section{The unimodular degree and the $w$-index}
\label{sec:unimodular-degree}

In this section, we define the unimodular degree and the $w$-index of a generalized Cartan matrix using divided-difference operators.
We prove divisibility of the $w$-indices along the right weak order and show that unimodular pairs exist in every degree below that of a given unimodular pair.
The characteristic map identifies the relevant divided-difference values with coefficients of products of Schubert divisor classes.
Using generalized invariants over finite fields, we prove finiteness of the unimodular degree and obtain upper bounds, relating them in finite type to the canonical $p$-dimension.

  Let $C$ be a generalized Cartan matrix with Weyl group $W=W(C)$.  Let $S=\Z[x_1,\ldots,x_n]$ denote the polynomial ring over the fundamental weights as in Section~\ref{ss:divided-diff}.

\begin{definition}
Let \(M\) be a monic monomial in \(S\), and let \(w\in W\). 
We say \((w,M)\) is a \emph{unimodular pair} if
$
\partial_w(M)=1
$. 
The element \(w\) is called a
\emph{unimodular group element}, and \(M\) a \emph{unimodular monomial}.
\end{definition}
Since \(\partial_w\) lowers degree by \(\ell(w)\), the equality
\(\partial_w(M)=1\) implies
$
\ell(w)=\deg M$.

\begin{definition}
The \emph{unimodular degree} of \(C\) is defined as
\begin{align*}
\operatorname{ud}(C):=
\sup\{  \deg M \mid\  & \text{$(w,M)$ is a unimodular pair for some $w\in W$}\}.
\end{align*}
If the set is unbounded, then we set $\operatorname{ud}(C)=\infty$.  In situations where $\operatorname{ud}(C)$ is finite, the supremum is a maximum.
\end{definition}

\begin{definition}
For \(w\in W\), define the \emph{\(w\)-index} of \(C\) by
\[
\iota_w(C)
:=
\gcd\left\{
\partial_w(M)\ \middle|\
M\text{ is a monic monomial and }\deg M=\ell(w)
\right\}.
\]
\end{definition}
Since \(\partial_w\) lowers degree by \(\ell(w)\), we have that \(\iota_w(C)\in \Z\).  Our goal is to estimate or compute the unimodular degrees and \(w\)-indices.

\begin{remark}
If \(w\) is unimodular, then \(\iota_w(C)=1\).  Note that the converse does not follow
formally from the definition.  The equality \(\iota_w(C)=1\) only implies
that an integral linear combination of the values \(\partial_w(M)\) is
equal to \(1\), or equivalently that there exists a homogeneous polynomial
\(f\in S\) of degree \(\ell(w)\) such that \(\partial_w(f)=1\). 
\end{remark}

\begin{remark}
If $C$ is of finite type, then after choosing the appropriate character/weight lattice,
the index \(\iota_{w_0}(C)\) for the longest element \(w_0\) recovers the
usual torsion-index construction.  See, for example, \cite{Grothendieck}
and \cite{Demazure}. 
\end{remark}

\begin{remark}
It is known that the value $\partial_w(M)$, where $M$ is a monic monomial of degree $\ell(w)$, is always a nonnegative integer (see \cite{Kumar}).
\end{remark}

The following straightforward observation turns out to be quite useful.
\begin{lemma}\label{lem:divis}
Suppose that \(w\le_R u\) in the right weak order; that is,
\(u=wv\) for some \(v\in W\) with
\(\ell(u)=\ell(w)+\ell(v)\). Then $\iota_w(C)\ \text{divides}\ \iota_u(C)$.

\end{lemma}

\begin{proof}
Write \(u=wv\) with \(\ell(u)=\ell(w)+\ell(v)\).
Then \(\partial_u=\partial_w\partial_v\).
For any monic monomial \(M\) of degree \(\ell(u)\), write
\[
\partial_v(M)=\sum_r a_r M_r,
\qquad a_r\in\Z,
\]
where each \(M_r\) is a monomial of degree \(\ell(w)\). Applying
\(\partial_w\), we obtain
\[
\partial_u(M)
=
\sum_r a_r\partial_w(M_r).
\]
By the definition of \(\iota_w(C)\), every \(\partial_w(M_r)\) is divisible
by \(\iota_w(C)\). Thus \(\iota_w(C)\) divides every value
\(\partial_u(M)\), and hence their gcd \(\iota_u(C)\).
\end{proof}

\begin{remark}
Lemma~\ref{lem:divis} does not extend to the strong Bruhat order.
For example, take
\[
C=\begin{pmatrix}
2&-2&-1\\
-2&2&0\\
-1&0&2
\end{pmatrix},
\qquad w=s_1s_2s_1,\qquad u=s_1s_2s_3s_1.
\]
Both words are reduced, and deleting $s_3$ shows that $w\lessdot u$
in the strong Bruhat order. The values of $\partial_w$ on
$x_1^3,x_1^2x_2,x_1x_2^2,x_2^3$ are $6,4,2,0$, respectively,
and its values on degree-three monomials involving $x_3$ vanish.
Thus $\iota_w(C)=2$, whereas
\[
\partial_u(x_1x_2x_3^2)
=\partial_1\partial_2\partial_3(x_2x_3^2)
=\partial_1\partial_2(x_1x_2)=1,
\]
so $\iota_u(C)=1$. This counterexample is ``smallest" in the sense that every element of length at most $2$ has index $1$, since
$\partial_e(1)=1$, $\partial_i(x_i)=1$, and
$\partial_i\partial_j(x_ix_j)=1$ for $i\ne j$.
\end{remark}

\subsection{The characteristic map}
Given a generalized Cartan matrix $C$,
let
\(G(C)\) be the associated minimal split complex Kac--Moody group
with simply connected root datum \cite{Kac,Kumar} (observe that no symmetrizability assumption is required for $C$ 
\cite[\S2]{Ki14}).
Let \(H\subset G(C)\) be the standard complex torus and let
\(\omega\) be the canonical conjugate-linear Chevalley involution.
Set
\[
K=G(C)^\omega,\qquad T=K\cap H.
\]
Then \(K\) is the unitary form and \(T\) is its maximal torus. (The term ``unitary form'' does not assert compactness: outside finite
type, \(K\) is not even locally compact \cite[\S\S1--2]{Ki14}.)
Let \(X=K/T\) be the associated flag space. Then \(H^*(X;\Z)\) has the
Schubert basis \(\{\sigma^w\}_{w\in W}\), with \(\sigma^w\) of degree
\(2\ell(w)\) \cite[\S4]{Ki14}.

Choose characters \(\lambda_i\in X^*(T)\) dual to the simple coroots,
so that \[\langle\lambda_i,\alpha_j^\vee\rangle=\delta_{i,j}.\]
The usual characteristic homomorphism
\(c_T\colon H^*(BT;\Z)\to H^*(X;\Z)\) sends
\(\lambda_i\) to \(\sigma^{s_i}\) \cite[Claim~3.1]{Ki14}.
Identifying \(x_i\) with \(\lambda_i\), we therefore obtain its restriction
\[
\psi\colon S\to H^*(X;\Z),\qquad x_i\mapsto\sigma^{s_i}.
\]
Here polynomial degree \(1\) corresponds to cohomological degree \(2\).
\begin{remark}
When the Cartan matrix \(C\) is singular, \(S\) is a polynomial subring of
\(H^*(BT;\Z)\), rather than the whole ring.  In particular, the latter has
\(n-\operatorname{rank}C\) additional degree-two generators.
These generators may be chosen to annihilate all simple coroots and hence have
zero image under \(c_T\). Thus \(\psi(S)=\operatorname{im}c_T\), the
subring generated by \(H^2(X;\Z)\) \cite[Claim~3.1]{Ki14}.
\end{remark}

We define the operators \(A_i\) on \(H^*(X;\Z)\) by 

\[A_i(\sigma^w):=\begin{cases}
    \sigma^{ws_i} & \text{if $\ell(ws_i)<\ell(w)$}\\
    0 & \text{if $\ell(ws_i)>\ell(w)$}.
\end{cases}\]

These operators were studied by Kitchloo in \cite{Ki14}.  By \cite[ Lemma~4.2, Claims~5.1, 5.2, Thm.~5.7]{Ki14}, these operators are twisted derivations
for the \(W\)-action satisfying 
\[s_i(\sigma^{s_j})=\sigma^{s_j}-\delta_{i,j}\sum_k c_{k,i}\sigma^{s_k}.\]
Hence \(\psi\circ\partial_i=A_i\circ\psi\),
since both sides are twisted derivations that agree on the generators
\(x_j\).

\begin{proposition}[Schubert expansion]\label{prop:schubert-expansion}
For \(f\in S\) homogeneous of degree \(d\),
\[
\psi(f)=\sum_{\ell(w)=d}\partial_w(f)\,\sigma^w,
\]
and \(\partial_{i_1}\cdots\partial_{i_d}(f)=0\) for every
non-reduced sequence \((i_1,\ldots,i_d)\).
\end{proposition}

\begin{proof}
By \cite[Lemma~4.1 and Thm.~4.3]{Ki14}, the coefficient of
\(\sigma^w\) in a class \(z\) of degree \(2\ell(w)\) is
\(A_{i_1}\cdots A_{i_d}(z)\) for any reduced word \((i_1,\ldots,i_d)\)
of \(w\), and \(A_{i_1}\cdots A_{i_d}=0\) on non-reduced words. Apply
this to \(z=\psi(f)\) and use \(\psi\circ\partial_i=A_i\circ\psi\).
\end{proof}

\begin{corollary}\label{cor:geometric-meaning}
Let \(m=\ell(w)\).
\begin{enumerate}
\item For a monomial \(M\in S_m\), \(\partial_w(M)\) is the coefficient of
\(\sigma^w\) in the corresponding product of divisor classes. In
particular, \(\partial_w(M)\ge0\) \cite{KumarNori}.
\item \(\iota_w(C)\Z\) is the image of \(\psi(S_m)\) under the
\(\sigma^w\)-coordinate.
\item In finite type, \(\iota_{w_0}(C)\) is the Grothendieck torsion
index of the simply connected group of type \(C\)
\cite{Grothendieck,Demazure}; see also \cite{To05,To05E8,CPZ13}.
\end{enumerate}
\end{corollary}

\begin{lemma}\label{lem:downward-propagation}
If \((w,M)\) is unimodular, then for every \(0\le k\le\ell(w)\) there
is a unimodular pair \((v,M')\) with \(\ell(v)=k\).
\end{lemma}

\begin{proof}
Write \(M=x_iM'\). By the Chevalley formula \cite{Chevalley},
\cite[Ch.~XI]{Kumar} and Proposition~\ref{prop:schubert-expansion},
\[
1=\partial_w(M)=\sum_{w=vs_\beta,\ v\lessdot w}
\langle\lambda_i,\beta^\vee\rangle\,\partial_v(M').
\]
All terms are nonnegative integers, so some \(\partial_v(M')=1\). Now
iterate.
\end{proof}

As a consequence, if for some $k\geq 1$ one has the property:
\[
    \iota_w(C)\neq 1
    \quad\text{for every }w\in W\text{ with }\ell(w)=k,
\]
then one obtains the following upper bound
\[
    \operatorname{ud}(C)\leq k-1.
\]

\subsection{Generalized invariants and finiteness}

Fix a prime \(p\). Write
\[
\overline S=\mathbb F_p[x_1,\ldots,x_n],
\qquad
\psi_p\colon\overline S\to H^*(X;\mathbb F_p)
\]
for the polynomial ring and the characteristic map modulo \(p\), respectively. A homogeneous \(f\in\overline S\) of degree \(d>0\) is a
\emph{generalized invariant} \cite{Kac85,KP85} if
\(\overline\partial_{i_1}\cdots\overline\partial_{i_d}(f)=0\) for all
sequences \((i_1,\ldots,i_d)\). By
Proposition~\ref{prop:schubert-expansion}, or by
\cite[Thm.~6.1]{Ki14}, these span \(\ker\psi_p\). Set
\[
R_p(C):=\overline S/\ker\psi_p\cong\psi_p(\overline S),
\qquad
m_p(C):=\max\{d\mid R_p(C)_d\neq0\}.
\]

\begin{theorem}[{Kac--Peterson, Kac \cite{KP85,Kac85};
\cite[Thms.~6.4, 6.6, Rem.~6.5, \S7]{Ki14}}]\label{thm:KP}
The ideal of generalized invariants is generated by a regular sequence
of maximal length. Hence \(R_p(C)\) is a finite-dimensional Poincar\'e
duality algebra, and \(H^*(X;\mathbb F_p)\) is a free
\(R_p(C)\)-module. If the regular sequence has polynomial degrees
\(d_i\), then \(m_p(C)=\sum_i(d_i-1)\).
\end{theorem}

\begin{theorem}\label{thm:finiteness}
For every prime \(p\),
\[
m_p(C)=\max\{\ell(w)\mid p\nmid\iota_w(C)\},
\qquad\text{hence}\qquad
\operatorname{ud}(C)\le m_p(C)<\infty .
\]
For odd \(p\), we have \(m_p(C)\le d_p(C)\), where \(d_p(C)\) is the top degree
of the coinvariant algebra
\(\overline S/\overline S^{W_p}_+\overline S\) and
\(W_p\) is the image of \(W\) in \(\mathrm{GL}_n(\mathbb F_p)\).
\end{theorem}

\begin{proof}
The algebra \(R_p(C)\) is generated in degree one. Its nonzero degrees are
precisely \(0,\ldots,m_p(C)\). By
Proposition~\ref{prop:schubert-expansion},
\[
R_p(C)_d\neq0
\quad\Longleftrightarrow\quad
p\nmid\iota_w(C)\text{ for some }w\text{ of length }d.
\] This gives the
formula for \(m_p(C)\). A unimodular pair \((w,M)\) has
\(\iota_w(C)=1\), so \(\ell(w)\le m_p(C)\). Finiteness follows from
Theorem~\ref{thm:KP}.

For odd \(p\), every \(h\in\overline S^{W_p}\) satisfies
\(\overline\partial_i(h)=0\), because \(\overline{\pi(\alpha_i)}\neq0\). Hence
\(\overline\partial_I(hf)=h\,\overline\partial_I(f)\), equaling 
\(0\) when \(\deg h>0\) and \(|I|=\deg(hf)\). Therefore
\(\overline S^{W_p}_+\overline S\subseteq\ker\psi_p\), which gives
\(m_p(C)\le d_p(C)\); see also \cite{NNS96}.
\end{proof}

\begin{corollary}\label{cor:cd-bound}
Let \(C\) be a Cartan matrix of finite type, let \(G(C)\) be the simply connected group
of type \(C\), and let \(N=\ell(w_0)\). Then \(R_p(C)\) is the mod-\(p\)
image of the characteristic map of \(G(C)\), so
\(\operatorname{cd}_p(G(C))=N-m_p(C)\) by \cite[Thm.~6.9]{KM06} and
\cite{Za07}. Consequently,
\[
\operatorname{ud}(C)\le N-\max_p\operatorname{cd}_p(G(C)).
\]
For example, \(\operatorname{cd}_3(\mathrm{F}_4)=8\) \cite{Za07}, so
\(\operatorname{ud}(\mathrm{F}_4)\le16\).
\end{corollary}

\section{The dihedral case}
\label{subsec:rank-two-imath}

In this section, we determine the unimodular degree and all $w$-indices for rank $2$ Cartan matrices.
We derive a product formula for the indices in terms of recursively defined dihedral polynomials, covering the finite, affine, and indefinite cases.
For the affine root system $\mathrm{A}_1^{(1)}$, these formulas give $\operatorname{ud}(C)=2$ and $\iota_w=(m-1)!$ for $\ell(w)=m\geq1$.

As input, consider the generalized Cartan matrix
\[
C=
\begin{pmatrix}
2 & a\\
b & 2
\end{pmatrix},
\ \text{with $a,b\in\mathbb Z_{\leq 0}$}.
\]
We also set 
\[
q:=ab,
\quad\text{and}\quad
\gamma:=\gcd(a,b),
\]
where the gcd is understood to be nonnegative.

If $C$ is indecomposable, then $a,b<0$ and hence $q>0$. There are
three cases based on the value of $q$:
\[
\begin{array}{c|c}
q & \text{type}\\
\hline
1,2,3 & \text{finite}\\
4 & \text{affine}\\
>4 & \text{indefinite}.
\end{array}
\]
The case $q=0$ corresponds to the decomposable Cartan matrix of type
$\mathrm{A}_1\times \mathrm{A}_1$.

\subsection{The unimodular degree}
On $\mathbb Z[x_1,x_2]$ the two reflections act by
\[
s_1(x_1)=-x_1-bx_2,\qquad s_1(x_2)=x_2,
\]
and
\[
s_2(x_1)=x_1,\qquad s_2(x_2)=-x_2-ax_1.
\]
Consequently,
\[
\partial_1(f)=\frac{f-s_1(f)}{2x_1+bx_2},
\quad\text{and}\quad
\partial_2(f)=\frac{f-s_2(f)}{2x_2+ax_1}.
\]


We first consider monomials of degree two and three.  Applying the operators $\partial_1$ and $\partial_2$ successively to all quadratic monomials in
$x_1$ and $x_2$ gives the following tables.  Note that there are only the two alternating
compositions for each degree, since $\partial_1^2=\partial_2^2=0$.
\[
\begin{array}{c|c|c}
f & \partial_1\partial_2(f) &\partial_2\partial_1(f)\\
\hline
x_1^2  & 0 & -b\\
x_1x_2 & 1 & 1\\
x_2^2  & -a & 0
\end{array}
\qquad\qquad 
\begin{array}{c|c|c}
f
& \partial_1\partial_2\partial_1(f)
& \partial_2\partial_1\partial_2(f)
\\ \hline
x_1^3
& b(1-q)
& 0
\\
x_1^2x_2
& q
& -b
\\
x_1x_2^2
& -a
& q
\\
x_2^3
& 0
& a(1-q)
\end{array}
\]
The degree two calculation shows that
\[
\operatorname{ud}(C)\geq2
\qquad\text{and}\qquad
\iota_w(C)=1
\quad\text{if }\ell(w)=2.
\]
In degree three, $\operatorname{ud}(C)\geq3$ if and only if at least
one of the corresponding Cartan integers $a,b$ is $-1$. Moreover,
\[
\iota_w(C)=\gamma
\qquad\text{if }\ell(w)=3.
\]

For monomials of degree four in $x_1,x_2$, compositions of four
operators are given by
\[
\begin{array}{c|c|c}
f
&
\partial_1\partial_2\partial_1\partial_2(f)
&
\partial_2\partial_1\partial_2\partial_1(f)
\\ \hline
x_1^4
&0
&b^2(q-1)(q-2)
\\
x_1^3x_2
&-b(q-1)
&-b(q-1)^2
\\
x_1^2x_2^2
&q(q-1)
&q(q-1)
\\
x_1x_2^3
&-a(q-1)^2
&-a(q-1)
\\
x_2^4
&a^2(q-1)(q-2)
&0
\end{array}.
\]
Thus, if $q\neq2$ and one of $a,b$ is $-1$, then
$\operatorname{ud}(C)=3$, whereas if $q=2$, then
$\operatorname{ud}(C)\geq4$.

For $q\geq2$ we have
\[
\iota_w(C)=\gamma(q-1)
\qquad\text{if }\ell(w)=4.
\]

Finally, for monomials of degree five we obtain
\[
\begin{array}{c|c|c}
f
&
\partial_1\partial_2\partial_1\partial_2\partial_1(f)
&
\partial_2\partial_1\partial_2\partial_1\partial_2(f)
\\ \hline
x_1^5
&
b^2(q-1)(q-2)(q^2-3q+1)
&0
\\
x_1^4x_2
&
-ab^2(q-1)(q-2)^2
&
b^2(q-1)(q-2)
\\
x_1^3x_2^2
&
q(q-1)^2(q-2)
&
-ab^2(q-1)(q-2)
\\
x_1^2x_2^3
&
-a^2b(q-1)(q-2)
&
q(q-1)^2(q-2)
\\
x_1x_2^4
&
a^2(q-1)(q-2)
&
-a^2b(q-1)(q-2)^2
\\
x_2^5
&
0
&
a^2(q-1)(q-2)(q^2-3q+1)
\end{array}.
\]
This shows that for $q=2$ we have
\[
\operatorname{ud}(C)=4,
\]
while for $q\geq3$ and $\ell(w)=5$,
\[
\iota_w(C)=\gamma^2(q-1)(q-2).
\]
To summarize, we obtain the following.

\begin{theorem}\label{thm:rank-two-ud}
Let
\[
C=
\begin{pmatrix}
2&a\\
b&2
\end{pmatrix}
\]
be an indecomposable $2\times2$ generalized Cartan matrix. Then
\[
\operatorname{ud}(C)=
\begin{cases}
2, & \text{if }a\neq-1\text{ and }b\neq-1,\\
4, & \text{if }ab=2,\\
3, & \text{otherwise}.
\end{cases}
\]
\end{theorem}


\subsection{The $w$-index}\label{subsec:rank-two-w-index}

Every element of \(W\) of length \(m\ge1\) is an alternating word. By the
symmetry \(1\leftrightarrow2\), \(a\leftrightarrow b\), it suffices to
consider \(D_m:=\partial_1\partial_2\partial_1\cdots\) (\(m\) factors).
Set
\[
\kappa_{m,r}:=D_m(x_1^{m-r}x_2^r)\in\Z[a,b],
\qquad
\iota_m(C):=\gcd_{0\le r\le m}\kappa_{m,r}.
\]
If the alternating word represents an element \(w\) of length \(m\), then \(\iota_m(C)=\iota_w(C)\) for this word.
For notational simplicity, let \(\bar a=-a\), \(\bar b=-b\), so that \(q=\bar a\bar b\) and
\(\gamma=\gcd(\bar a,\bar b)\). Following \cite[\S10]{Ki14}, define
\(\mu_0=\nu_0=0\), \(\mu_1=\nu_1=1\), and
\[
\mu_{j+1}=\bar a\,\nu_j-\mu_{j-1},\qquad
\nu_{j+1}=\bar b\,\mu_j-\nu_{j-1}.
\]
Note that in \cite{Ki14}, Kitchloo denotes these parameters by \(c_j,d_j\). Define the \emph{dihedral polynomials}
\(P_r(q)\) by \(P_0=0\), \(P_1=P_2=1\), and
\begin{equation}\label{eq:P-recursions}
P_{2r+1}=qP_{2r}-P_{2r-1},\qquad P_{2r+2}=P_{2r+1}-P_{2r}.
\end{equation}
Thus \(P_3=q-1\), \(P_4=q-2\), \(P_5=q^2-3q+1\), and
\(P_6=(q-1)(q-3)\). An induction gives
\begin{equation}\label{eq:mu-nu-P}
\mu_{2k+1}=\nu_{2k+1}=P_{2k+1}(q),\qquad
\mu_{2k}=\bar a\,P_{2k}(q),\qquad
\nu_{2k}=\bar b\,P_{2k}(q).
\end{equation}
The \(P_r\) are Chebyshev polynomials of the second kind:
\(P_{2k+1}(4t^2)=U_{2k}(t)\) and \(2tP_{2k}(4t^2)=U_{2k-1}(t)\). They
are also the quantum integers of \cite[\S13]{BK11} and \cite[\S7.1]{BR15}.

\begin{proposition}\label{thm:explicit-normalized-row}
Let \(F_m=\prod_{r=3}^{m-1}P_r(q)\). For \(0\le s\le k\), the following
hold in \(\Z[a,b]\):
\[
\begin{aligned}
\kappa_{2k,2s}&=F_{2k}\,\bar a^{\,s}\bar b^{\,k-s}P_{2s},\\
\kappa_{2k,2s+1}&=F_{2k}\,\bar a^{\,s}\bar b^{\,k-s-1}P_{2s+1}\quad(s<k),\\
\kappa_{2k+1,2s}&=F_{2k+1}\,\bar a^{\,s}\bar b^{\,k-s}P_{2k+1-2s},\\
\kappa_{2k+1,2s+1}&=F_{2k+1}\,\bar a^{\,s+1}\bar b^{\,k-s}P_{2k-2s}.
\end{aligned}
\]
\end{proposition}

\begin{proof}


Let \(\sigma_m\) (respectively \(\tau_m\)) be
the Schubert class of the alternating word of length \(m\) ending with
\(s_1\) (respectively \(s_2\)).   By Proposition~\ref{prop:schubert-expansion}, \(\kappa_{m,r}\) is the
coefficient of \(\sigma_m\) (for \(m\) odd) or of \(\tau_m\) (for \(m\)
even) in \(\psi(x_1^{m-r}x_2^r)\). Kitchloo's relations given in \cite[Thm.~10.1]{Ki14}
imply \(\psi(x_1^j)=\nu_1\cdots\nu_j\,\sigma_j\). The relations also show that
multiplication by \(\psi(x_2)\) corresponds to multiplication of the \(\sigma\)-coefficient in degree \(j\) by \(\mu_j\). Hence, for \(m\) odd,
\[
\kappa_{m,r}=\nu_1\cdots\nu_{m-r}\;\mu_{m-r}\cdots\mu_{m-1},
\]
and symmetrically, for \(m\) even,
\[
\kappa_{m,r}=\mu_1\cdots\mu_r\;\nu_r\cdots\nu_{m-1}.
\]
Substituting Equation \eqref{eq:mu-nu-P} and counting the even indices gives the
stated formulas.
\end{proof}

\begin{theorem}\label{thm:imath-exact}
Let
\(C=\left(\begin{matrix}2&a\\ b&2\end{matrix}\right)\) with
\(q=ab\) and  \(\gamma=\gcd(a,b)\).  Then for every \(m\ge1\), we have
\[
\iota_m(C)=\gamma^{\lfloor(m-1)/2\rfloor}\Bigl|\prod_{r=3}^{m-1}P_r(q)\Bigr|.
\]
\end{theorem}

\begin{proof}
By Equation \eqref{eq:P-recursions}, \(P_{2r+1}(0)=(-1)^r\) and hence
\(P_{2r+1}(q)\) is coprime to \(a\) and to \(b\). 

Recall that \(F_m=\prod_{r=3}^{m-1}P_r(q)\).  By Proposition \ref{thm:explicit-normalized-row}, for \(m=2k\), every polynomial \(\kappa_{m,r}/F_m\) carries at least \(k-1\)
factors from \(\bar a,\bar b\). In particular, the values of \(\kappa_{m,r}/F_m\) for \(r=1\) and \(r=2k-1\)
are \(\bar b^{\,k-1}\) and \(\bar a^{\,k-1}P_{2k-1}\), whose gcd is
\(\gamma^{k-1}\).

For \(m=2k+1\), every  \(\kappa_{m,r}/F_m\) carries at least \(k\) such factors from \(\bar a,\bar b\). For \(r=0\) and \(r=2k\), we have that  \(\kappa_{m,r}/F_m\) is \(\bar b^{\,k}P_{2k+1}\) and
\(\bar a^{\,k}\), respectively, whose gcd is \(\gamma^k\).
\end{proof}

\begin{remark}
The first values from Theorem \ref{thm:imath-exact} are
\[
\begin{aligned}
\iota_3(C)&=\gamma,\\
\iota_4(C)&=\gamma|q-1|,\\
\iota_5(C)&=\gamma^2|(q-1)(q-2)|,\\
\iota_6(C)&=\gamma^2|(q-1)(q-2)(q^2-3q+1)|.
\end{aligned}
\]
In finite type (\(q=1,2,3\)), the factor \(P_{m_{1,2}}(q)\) vanishes at the finite Coxeter exponent $m_{1,2}$ and hence \(\iota_m(C)=0\) for \(m>m_{1,2}\). At every integer \(q\), consecutive values \(P_r(q)\) are coprime by
the Cassini identities \(P_r^2-qP_{r-1}P_{r+1}=1\) (\(r\) odd) and
\(qP_r^2-P_{r-1}P_{r+1}=1\) (\(r\) even), for \(r\ge2\).
\end{remark}

\begin{example}
For \(\mathrm{A}_1^{(1)}\) we have \(\bar a=\bar b=2\), so \(\mu_j=\nu_j=j\).
The proof above gives \(\kappa_{m,r}\in(m-1)!\,\Z\), with
\(\kappa_{m,1}=(m-1)!\) for \(m\) even and \(\kappa_{m,m-1}=(m-1)!\) for \(m\)
odd. Hence \(\iota_m(C)=(m-1)!\). This reflects the binomial
(divided-power) structure of \cite[Thm.~10.3]{Ki14}.
\end{example}

\begin{remark}\label{rem:rank-two-mod-p}
Let \(q\ge4\), and let \(k(p)\) be the smallest \(k\) such that
\(p\mid\gcd(\mu_k,\nu_k)\). Kitchloo computes \(k(p)\) explicitly in 
\cite[Thm.~10.7]{Ki14}.  Specifically, he shows

\[k(p)=\begin{cases}
    2p & \text{if \(p\) divides exactly one of \(a,b\)},\\
     p & \text{if \(q\equiv4\pmod p\)}.   
\end{cases}\]
If \(p\) is not in one of the cases above, then \(k(p)\) is the order of a root of \(x^2-(q-2)x+1\) in \(\mathbb F_{p^2}^\times\).  Kitchloo also shows that \(H^*(X;\mathbb F_p)\otimes_{R_p(C)}\mathbb F_p\) has
Poincar\'e series \(1/(1-t^{k(p)})\). With the freeness of
Theorem~\ref{thm:KP}, this gives \(m_p(C)=k(p)\), and therefore
\(\operatorname{ud}(C)\le\min_p k(p)\).

For \(\mathrm{A}_1^{(1)}\), \(k(2)=2\), which recovers
\(\operatorname{ud}(C)=2\). For \((a,b)=(-2,-3)\), we have
\(\min_p k(p)=k(5)=3\) and \(\iota_3(C)=\gamma=1\). However,
\(\operatorname{ud}(C)=2\) by Theorem \ref{thm:rank-two-ud}.
So \(\iota_w(C)=1\) does not imply that \(w\) is unimodular.

For generalized invariants of rank-two modular reflection groups, see
\cite{Ag16}.
\end{remark}

\section{Chain methods}
\label{sec:chain-methods}

In this section, we extend the $1$-chain and $2$-chain methods of \cite{Za23} to obtain
lower bounds for the unimodular degree.
A $1$-chain of length $k$ yields a divided-difference operator sending
a pure power of degree $k$ to $1$, while a $2$-chain of length $k$
yields one sending a pure power of degree $2k-1$ to $1$.
We prove these identities by induction and a generating-function argument, respectively.
We also give geometric proofs using longest elements in finite Weyl groups
and the interpretation of the relevant powers as hyperplane classes on projective spaces.

Set $y_i=x_i-\pi(\alpha_i)=s_i(x_i)$. If $M$ is a monomial independent of $x_i$, then the twisted Leibniz rule gives
$\partial_i(Mf)=M\partial_i(f),$ and
\begin{equation}\label{eq:divided-power}
\partial_i(x_i^e)=\sum_{m=1}^e x_i^{m-1}y_i^{e-m},\qquad e\geq1.
\end{equation}
Also, for pairwise distinct $j_1,\ldots,j_k$, we have
\[
\partial_{j_1}\cdots\partial_{j_k}(x_{j_1}\cdots x_{j_k})=1.
\]
In particular, if \(C=(c_{i,j})\) is an $n\times n$ generalized Cartan matrix, then $\operatorname{ud}(C)\geq n$.

\begin{definition}[{\cite{Za23}}]
Let \(C=(c_{i,j})\).  A tuple $(i_1,\ldots,i_k)$ of pairwise distinct indices is a
\emph{$1$-chain} if
\[
c_{i_j,i_{j+1}}=-1\quad(1\leq j<k),\qquad
c_{i_j,i_\ell}=0\quad(|j-\ell|\geq2).
\]
Every one-element tuple is a $1$-chain. Note that no condition is imposed
on the transposed entries $c_{i_{j+1},i_j}$, $1\leq j<k$, other than that they are nonzero.
\end{definition}

\begin{theorem}\label{thm:one-chain}
Let $(i_1,\ldots,i_k)$ be a $1$-chain and let $M$ be a monomial
coprime to $x_{i_1}\cdots x_{i_k}$. Then
\[
\partial_{i_1}\cdots\partial_{i_k}(x_{i_k}^e M)
=\begin{cases}
0,&0\leq e<k,\\
M,&e=k.
\end{cases}
\]
\end{theorem}

The proof is taken directly from \cite{Za23}; we give a shortened presentation.
\begin{proof}
Relabel the chain as $(1,\ldots,k)$ and argue by induction on $k$.
The case $k=1$ is immediate. For $k>1$, write
$y_k=x_{k-1}+z_k$, where $z_k$ is independent of $x_1,\ldots,x_{k-1}$.
By Equation \eqref{eq:divided-power},
\[
\partial_k(x_k^e M)
=\sum_{m=1}^e x_k^{m-1}(x_{k-1}+z_k)^{e-m}M.
\]
If $e<k$, every term has $x_{k-1}$-degree less than $k-1$ and is
annihilated by $\partial_1\cdots\partial_{k-1}$ by induction.
If $e=k$, then the only term of $x_{k-1}$-degree $k-1$ is
$x_{k-1}^{k-1}M$, which maps to $M$.  All other terms vanish, which proves the theorem.
\end{proof}

\begin{definition}[{\cite{Za23}}]
A tuple $(i_1,\ldots,i_k)$ of pairwise distinct indices, with $k\geq2$,
is a \emph{$2$-chain} if
\[
\begin{gathered}
c_{i_j,i_{j+1}}=c_{i_{j+1},i_j}=-1\quad(1\leq j\leq k-2),\\
c_{i_{k-1},i_k}=-2,\qquad c_{i_k,i_{k-1}}=-1,\qquad
c_{i_j,i_\ell}=0\quad(|j-\ell|\geq2).
\end{gathered}
\]
\end{definition}

\begin{theorem}\label{thm:2-chain}
Let $(i_1,\ldots,i_k)$ be a $2$-chain and let $M$ be a monomial
coprime to $x_{i_1}\cdots x_{i_k}$. Then
\[
\partial_{i_1}\cdots\partial_{i_{k-1}}\partial_{i_k}
\partial_{i_{k-1}}\cdots\partial_{i_1}(x_{i_1}^e M)
=\begin{cases}
0,&0\leq e<2k-1,\\
M,&e=2k-1.
\end{cases}
\]
\end{theorem}

\begin{proof}
Relabel the chain as $(1,\ldots,k)$ and set
$S_{\mathrm{out}}=\Z[x_\ell:\ell\notin\{1,\ldots,k\}]$.  Define the operator 
$$\Theta_{1,k}:=\partial_1\cdots\partial_{k-1}\partial_k
\partial_{k-1}\cdots\partial_1.$$
Observe that this operator is $S_{\mathrm{out}}$-linear, so it suffices to take $M=1$.

Let
\[
u_j=x_1-\sum_{\ell<j}\pi(\alpha_\ell)\quad(1\leq j\leq k),
\quad\text{and}\quad \eta=2u_k-\pi(\alpha_k).
\]
The chain conditions give
\[
\langle u_j,\alpha_i^\vee\rangle
=\delta_{i,1}-\sum_{\ell<j}c_{i,\ell}
=\begin{cases}
1,&j=i,\\
-1,&j=i+1\text{ and }i<k,\\
0,&\text{otherwise}.
\end{cases}
\]
Thus $s_i$ exchanges $u_i,u_{i+1}$ for $i<k$, while $s_k$ sends
$u_k$ to $\eta-u_k$.  Every other $u_j$ ($j\neq i,i+1$) are fixed by $s_i$ .
Moreover, $\eta\in S_{\mathrm{out}}$ is invariant under these reflections,
$\pi(\alpha_i)=u_i-u_{i+1}$ for $i<k$, and $\pi(\alpha_k)=2u_k-\eta$.
Since $u_1=x_1$ and $u_j=x_j-x_{j-1}+a_j$ with $a_j\in S_{\mathrm{out}}$ for $j>1$,
this is an integral change of coordinates. We conclude that $S=S_{\mathrm{out}}[u_1,\ldots,u_k]$.

Next we claim the coefficientwise identity
\begin{equation}\label{eq:two-chain-generating}
\Theta_{1,k}\left(\frac1{1-tu_1}\right)
=\frac{t^{2k-1}}{\displaystyle\prod_{j=1}^k
(1-tu_j)(1-t\eta+tu_j)}.
\end{equation}
For $k=1$, this follows immediately by applying the reflection
$u_1\mapsto\eta-u_1$. For $k>1$, write
$\Theta_{1,k}=\partial_1\Theta_{2,k}\partial_1$, where
$\Theta_{2,k}=\partial_2\cdots\partial_k\cdots\partial_2$.
Since
\[
\partial_1\left(\frac1{1-tu_1}\right)
=\frac{t}{(1-tu_1)(1-tu_2)},
\]
induction on the variables $u_2,\ldots,u_k$ gives
\[
\Theta_{2,k}\partial_1\left(\frac1{1-tu_1}\right)
=\frac{t^{2k-2}}{(1-tu_1)\displaystyle\prod_{j=2}^k
(1-tu_j)(1-t\eta+tu_j)}.
\]
Writing this expression as $J/(1-t\eta+tu_2)$, we have $s_1(J)=J$ and
\[
\partial_1\left(\frac1{1-t\eta+tu_2}\right)
=\frac{t}{(1-t\eta+tu_1)(1-t\eta+tu_2)}.
\]
This proves \eqref{eq:two-chain-generating}. Its right-hand side is
$t^{2k-1}(1+O(t))$, so comparison of coefficients gives both assertions,
since $u_1=x_1$.
\end{proof}

We now give geometric proofs of Theorems~\ref{thm:one-chain} and
\ref{thm:2-chain}.  They use the embedding of the chain word into a
reduced expression for the longest element of a finite Weyl group,
and the normalization of the top divided-difference operator.  The geometric input below identifies the
particular monomial as a hyperplane class on projective space.

\subsubsection*{The longest-element normalization}

Let $G$ be a split simply connected group of type $\mathrm{A}_k$ or $\mathrm{C}_k$,
with Borel subgroup $B$ and Weyl group $W$.  Write $w_0$ for the
longest element.  The BGG--Demazure description of the characteristic
map identifies the top divided difference $\partial_{w_0}$ on a
homogeneous polynomial of degree $\ell(w_0)$ with its degree on $G/B$
(with the usual normalization of the characteristic map).  In these
types the torsion index \cite{Grothendieck} is $1$; equivalently, the image of the top-degree characteristic map is all of $\Z$.

For a standard maximal parabolic $Q$, let $w_Q$ be the longest
element of its Weyl group $W_Q$, and let $w^Q$ be the longest minimal
representative of $W/W_Q$.  Then
\[
 w_0=w^Q w_Q,\qquad
 \ell(w_0)=\ell(w^Q)+\ell(w_Q),
\]
so the divided differences factor accordingly.  Geometrically, the
operator $\partial_{w^Q}$ is the degree (pushforward to a point)
for characteristic classes on $G/Q$.  The latter interpretation,
rather than the gcd statement alone, will evaluate the specific
powers appearing in the chain theorems.

\begin{proof}[Alternative proof of Theorem~\ref{thm:one-chain}]
Relabel the chain as $(1,\ldots,k)$ and assume, in addition, that
$c_{j+1,j}=-1$ for $1\le j<k$, so that its Cartan submatrix is of type $\mathrm{A}_k$.
(The definition of a $1$-chain does not impose this condition; the general
case is covered by the algebraic proof above, which uses only the entries
$c_{j,j+1}$.)
The word
\[
 w=s_1s_2\cdots s_k
\]
is reduced, has length $k$, and is the longest minimal coset
representative for the maximal parabolic $Q_k$ (with the convention
that $W_{Q_k}$ is generated by $s_1,\ldots,s_{k-1}$).
It can be completed to a reduced expression for $w_0$ by adjoining
a reduced word for the longest element of $W_{Q_k}$.

For simply connected $G=\mathrm{SL}_{k+1}$, the quotient $G/Q_k$
is canonically a projective space $\mathbb P^k$ (the projective
space of hyperplanes in the standard representation).  The
fundamental weight $x_k$ determines the positive generator
$h=c_1(\mathcal O_{\mathbb P^k}(1))$ of its Picard group.
The parabolic BGG--Demazure pushforward formula therefore gives
\[
 \partial_1\cdots\partial_k(x_k^k)
 =\int_{\mathbb P^k}h^k=1.
\]
The degree-lowering property yields
$\partial_1\cdots\partial_k(x_k^e)=0$ for $e<k$.
Finally, if $M$ involves no variable indexed by the chain, then
$s_i(M)=M$ for all $1\le i\le k$.  Thus the operators are linear
over $\Z[x_j:j\notin\{1,\ldots,k\}]$, and multiplication by $M$
gives both assertions.  The same reasoning applies to a chain
inside an arbitrary generalized Cartan matrix, since the relevant
operators depend only on the Cartan entries along the chain and
are linear over the remaining variables.
\end{proof}

\begin{proof}[Alternative proof of Theorem~\ref{thm:2-chain}]
After relabelling, the Cartan submatrix of the $2$-chain
$(1,\ldots,k)$ is of type $\mathrm{C}_k$ in our convention:
$c_{k-1,k}=-2$ and $c_{k,k-1}=-1$.  The palindromic word
\[
 w=s_1s_2\cdots s_{k-1}s_k s_{k-1}\cdots s_2s_1
\]
is reduced and has length $2k-1$.  It is the longest minimal
representative of $W/W_{Q_1}$, where $W_{Q_1}$ is generated by
$s_2,\ldots,s_k$.  In particular, it extends to a reduced
expression for the longest element $w_0$ of type $\mathrm{C}_k$.

Take $G=\mathrm{Sp}_{2k}$.  Every line in its standard symplectic
representation is isotropic, so
\[
 G/Q_1\simeq\mathbb P^{2k-1}.
\]
The fundamental weight $x_1$ corresponds to the hyperplane class
\[
h=c_1(\mathcal O_{\mathbb P^{2k-1}}(1)).
\]
The parabolic
BGG--Demazure pushforward formula gives
\[
 \partial_1\cdots\partial_{k-1}\partial_k
 \partial_{k-1}\cdots\partial_1(x_1^{2k-1})
 =\int_{\mathbb P^{2k-1}}h^{2k-1}=1.
\]
The same operator kills $x_1^e$ for $e<2k-1$ by degree.
Since all the simple reflections indexed by the chain fix every
variable outside it, the operator is linear over the polynomial
ring in those variables.  Multiplying by an admissible monomial
$M$ proves the two assertions in full generality.
\end{proof}

\section{Lower bounds for the unimodular degree}
\label{sec:lower-bounds}

We apply the chain methods of Section~4 to obtain explicit lower bounds
for the unimodular degree in finite and affine types.
We recall the finite-type computations of \cite{Za23} and extend the
construction to all untwisted and twisted affine Cartan matrices.
The bounds are summarized in tables and justified by explicit monomials
or sequences of chain deletions.

\subsection{Finite Cartan matrices}

The finite-type computations were carried out in \cite{Za23}; we include
the resulting bounds and their chain constructions for the sake of completeness.
We use Kac's convention, so $c_{n-1,n}=-2$ and $c_{n,n-1}=-1$ in type $\mathrm{C}_n$,
whereas $c_{n-1,n}=-1$ and $c_{n,n-1}=-2$ in type $\mathrm{B}_n$.

\begin{proposition}\label{prop:classical-ud-lower-bounds}\label{prop:exceptional-ud-lower-bounds}
Let $C$ be an indecomposable Cartan matrix of finite type and rank $n$.
The chain theorems give \(\operatorname{ud}(C)\ge L\), where \(L\) is listed below.
\[
\setlength{\arraycolsep}{3pt}
\begin{array}{@{}c|c|c|c|c|c|c|c|c|c@{}}
 C & \mathrm{A}_n & \mathrm{B}_n & \mathrm{C}_n & \mathrm{D}_n
   & \mathrm{E}_6 & \mathrm{E}_7 & \mathrm{E}_8 & \mathrm{F}_4 & \mathrm{G}_2 \\ \hline
 L & \tfrac{n(n+1)}{2} & \tfrac{n(n+1)}{2} & n^2 & \tfrac{(n-1)(n+2)}{2}
   & 19 & 26 & 34 & 11 & 3
\end{array}
\]
Moreover, for types $\mathrm{A}_n$ and $\mathrm{C}_n$ we have the equality $\operatorname{ud}(C)=L$.
\end{proposition}

\begin{proof}
At each step, remove the last vertex of a
$1$-chain or the first vertex of a $2$-chain, applying the corresponding
chain theorem (Theorem \ref{thm:one-chain} or \ref{thm:2-chain}) to its pure power.

For $\mathrm{A}_n$, successively use $(1,\ldots,j)$ for $j=n,\ldots,1$.
For $\mathrm{B}_n$, we have $c_{n-1,n}=-1$, so the tuples $(1,\ldots,j)$ are again
$1$-chains and the $\mathrm{A}_n$ construction applies verbatim. For $\mathrm{C}_n$, use the $2$-chains $(j,\ldots,n)$ for
$j=1,\ldots,n-1$, followed by $(n)$.
For $\mathrm{D}_n$, with fork leaves $n-1,n$ attached to $n-2$, first use
$(1,\ldots,n-2,n-1)$ and then apply the $\mathrm{A}_{n-1}$ construction to
the remaining path. The resulting monomials and degrees are
\[
\setlength{\arraycolsep}{3pt}
\begin{array}{@{}c|c|c|c|c@{}}
 C & \mathrm{A}_n & \mathrm{B}_n & \mathrm{C}_n & \mathrm{D}_n \\ \hline
 M & \prod_{j=1}^n x_j^j & \prod_{j=1}^n x_j^j & \prod_{j=1}^n x_j^{2(n-j)+1} & x_{n-1}^{n-1}x_n^{n-1}\prod_{j=1}^{n-2}x_j^j \\[2pt]
 \deg M & n(n+1)/2 & n(n+1)/2 & n^2 & (n-1)(n+2)/2
\end{array}
\]
Each monomial maps to $1$ under the corresponding composition.
For $\mathrm{A}_n$ and $\mathrm{C}_n$, its degree equals the longest Weyl-group length,
so the bounds are equalities.

For $\mathrm{E}_n$, $n=6,7,8$, number the diagram
$1-3-4-\cdots-n$ with vertex $2$ attached to $4$.
Use the $1$-chains $(n,\ldots,4,3,1)$, $(n,\ldots,4,2)$,
then $(n,\ldots,j)$ for $j=3,\ldots,n$.
The resulting monomials are
\[
\setlength{\arraycolsep}{3pt}
\begin{array}{@{}c|c|c|c@{}}
 C & \mathrm{E}_6 & \mathrm{E}_7 & \mathrm{E}_8 \\ \hline
 M & x_1^5x_2^4x_3^4x_4^3x_5^2x_6 & x_1^6x_2^5x_3^5x_4^4x_5^3x_6^2x_7 & x_1^7x_2^6x_3^6x_4^5x_5^4x_6^3x_7^2x_8 \\[2pt]
 \deg M & 19 & 26 & 34
\end{array}
\]
For $\mathrm{F}_4$, take $c_{2,3}=-2$, $c_{3,2}=-1$ on the path $1-2-3-4$.
The $2$-chains $(1,2,3)$ and $(2,3)$, followed by the $1$-chains
$(4,3)$ and $(4)$, map $x_1^5x_2^3x_3^2x_4$ to $1$, giving the bound $11$.
For $\mathrm{G}_2$, take $c_{1,2}=-1$, $c_{2,1}=-3$. The $1$-chains $(1,2)$ and $(1)$
give $\partial_1\partial_2\partial_1(x_1x_2^2)=1$, hence the bound $3$.
\end{proof}

\begin{remark}
The bounds for $\mathrm{A}_n$ and $\mathrm{C}_n$ are optimal by the longest-element bound.
For the simply laced types, Devyatov \cite{Dv17} determines the maximal degree
of a multiplicity-free product of Schubert divisors, that is, of a product
whose coefficient at some Schubert class equals $1$. By
Corollary~\ref{cor:geometric-meaning} this maximal degree is
$\operatorname{ud}(C)$. His values are $n(n+1)/2$ for $\mathrm{A}_n$,
$n(n+1)/2-1$ for $\mathrm{D}_n$ ($n\ge4$), and $n(n+1)/2-2$ for
$\mathrm{E}_n$ ($n=6,7,8$). Since $(n-1)(n+2)/2=n(n+1)/2-1$, the bounds
for $\mathrm{D}_n$ and $\mathrm{E}_6,\mathrm{E}_7,\mathrm{E}_8$ are optimal as well.
The bound for $\mathrm{F}_4$ is also optimal: an exhaustive brute-force computation
of all Weyl-group elements and all monic monomials of matching degree gives
\(\operatorname{ud}(\mathrm{F}_4)=11\).
There are six unimodular pairs in degree $11$ and none in degrees
$12$ through $24$.
The bound for $\mathrm{G}_2$ is optimal by Theorem~\ref{thm:rank-two-ud}.
Thus, among the indecomposable finite types, only for $\mathrm{B}_n$ with
$n\ge4$ is it unknown whether the bound is optimal.
For $\mathrm{B}_2=\mathrm{C}_2$, the $2$-chain $(2,1)$ followed by $(1)$ gives the optimal
value $4$. For $\mathrm{B}_3$, an exhaustive computation of the same kind as for
$\mathrm{F}_4$ gives \(\operatorname{ud}(\mathrm{B}_3)=6\), so the bound is attained.
The exceptional constructions use only $1$-chains for $\mathrm{E}_n$ and $\mathrm{G}_2$,
and both chain types for $\mathrm{F}_4$.
\end{remark}

\subsection{Untwisted affine Cartan matrices}\label{subsec:untwisted_affine}

We now extend the finite-type computations of \cite{Za23} to the
untwisted affine diagrams in Table~\ref{tab:aff1}.

\begin{proposition}\label{prop:affine-ud-lower}
For the untwisted affine Cartan matrices in Kac's Table~Aff~1,
the chain theorems give \(\operatorname{ud}(C)\ge L\), where \(L\) is listed below.
\[
\setlength{\arraycolsep}{2.2pt}
\begin{array}{@{}c|c|c|c|c|c|c|c|c|c|c|c@{}}
 C & \mathrm{A}_1^{(1)} & \mathrm{A}_\ell^{(1)}
   & \mathrm{B}_3^{(1)} & \mathrm{B}_\ell^{(1)}
   & \mathrm{C}_\ell^{(1)} & \mathrm{D}_\ell^{(1)}
   & \mathrm{E}_6^{(1)} & \mathrm{E}_7^{(1)} & \mathrm{E}_8^{(1)}
   & \mathrm{F}_4^{(1)} & \mathrm{G}_2^{(1)}\\
 & &  (\ell\ge2) & & (\ell\ge4) & (\ell\ge2) & (\ell\ge4) & & & & & \\ \hline
 L & 2 & \tfrac{\ell(\ell+3)}{2} & 9 & \tfrac{\ell(\ell+3)}{2}-1
   & \ell^2+1 & \tfrac{(\ell-1)(\ell+4)}{2}
   & 24 & 33 & 43 & 15 & 6
\end{array}
\]
\end{proposition}

\begin{proof}
Lists given in this proof denote $1$-chains unless marked with a superscript $[2]$ for $2$-chains, and are
written in deletion order. Summing their operator lengths gives the bounds.

\emph{$\mathrm{A}_\ell^{(1)}$.} For $\ell=1$, use two singletons.
For $\ell\geq2$, remove an endpoint of an induced path on $\ell$
vertices, then apply the $\mathrm{A}_\ell$ construction to the remaining path.
The lengths $\ell,\ell,\ell-1,\ldots,1$ sum to $\ell(\ell+3)/2$.

\emph{$\mathrm{B}_\ell^{(1)}$.} Attach leaves $0,1$ to $2$ and use the path
$2-3-\cdots-\ell$, where $c_{\ell-1,\ell}=-1$ and $c_{\ell,\ell-1}=-2$.
Thus $(0,2,3,\ldots,\ell)$ is a $1$-chain and $(\ell,\ell-1)$ is a $2$-chain.
For $\ell\geq4$, use
\[
\begin{gathered}
(0,2,3,\ldots,\ell),\quad(\ell-1,\ldots,2,0),\\
(1,2,\ldots,\ell-1),\quad(1,2,\ldots,\ell-2),\quad\ldots,\quad(1,2),\quad(1).
\end{gathered}
\]
The lengths $\ell,\ell-1,\ell-1,\ell-2,\ldots,1$ sum to
$\ell(\ell+3)/2-1$ and the monomial is
$x_\ell^{\ell}x_0^{\ell-1}\prod_{j=1}^{\ell-1}x_j^{j}$.
For $\mathrm{B}_3^{(1)}$, use
$(0,2,1),(2,0),(3,2)^{[2]},(2)$, giving $3+2+3+1=9$.

\emph{$\mathrm{C}_\ell^{(1)}$.} On the path $0-1-\cdots-\ell$, remove $0$
as a singleton, then use $(j,\ldots,\ell)^{[2]}$ for
$j=1,\ldots,\ell-1$ and finally $(\ell)$.
The lengths $1,2\ell-1,2\ell-3,\ldots,3,1$ sum to $\ell^2+1$.

\emph{$\mathrm{D}_\ell^{(1)}$.} Attach leaves $0,1$ to $2$ and leaves
$\ell-1,\ell$ to $\ell-2$. Use
\[
\begin{gathered}
(0,2,\ldots,\ell-2,\ell-1),\quad
(\ell,\ell-2,\ldots,2,0),\quad 
(1,2,\ldots,\ell-2,\ell),
\end{gathered}
\]
then remove endpoints of the remaining $\mathrm{A}_{\ell-2}$ path.
The total is $$3(\ell-1)+(\ell-2)(\ell-1)/2=(\ell-1)(\ell+4)/2.$$

\emph{$\mathrm{E}_6^{(1)}$.} Label the three arms
$a_1-a_2-c$, $b_1-b_2-c$, $d_1-d_2-c$ and use
\[
\begin{gathered}
(a_1,a_2,c,b_2,b_1),\quad(a_1,a_2,c,b_2),\\
(a_1,a_2,c,d_2,d_1),\quad(a_1,a_2,c,d_2),\\
(c,a_2,a_1),\quad(c,a_2),\quad(c).
\end{gathered}
\]
The lengths $5,4,5,4,3,2,1$ sum to $24$.

\emph{$\mathrm{E}_7^{(1)}$.} On the path $0-2-\cdots-6$ with $7$ attached
to $3$, use
\[
\begin{gathered}
(0,\ldots,6),\quad(0,\ldots,5),\quad 
(0,\ldots,4),\quad(0,1,2,3,7),
\end{gathered}
\]
then $(1,\ldots,j)$ for $j=3,2,1,0$.
The lengths $7,6,5,5,4,3,2,1$ sum to $33$.

\emph{$\mathrm{E}_8^{(1)}$.} On the path $0-1-\cdots-7$ with $8$ attached
to $5$, use
\[
\begin{gathered}
(0,\ldots,7),\quad(0,\ldots,6),\quad 
(0,1,2,3,4,5,8),
\end{gathered}
\]
then $(1,\ldots,j)$ for $j=5,4,\ldots,0$.
The lengths $8,7,7,6,5,4,3,2,1$ sum to $43$.

\emph{$\mathrm{F}_4^{(1)}$.} On $0-1-2-3-4$, we have $c_{2,3}=-1$ and $c_{3,2}=-2$,
so $(0,1,2,3,4)$ is a $1$-chain. The chains $(0,\ldots,j)$ for
$j=4,3,\ldots,0$ have lengths $5,4,3,2,1$, giving $15$, with monomial
$x_0x_1^2x_2^3x_3^4x_4^5$.

\emph{$\mathrm{G}_2^{(1)}$.} The diagram $0-1\Rrightarrow2$ has Cartan entries
$(c_{1,2},c_{2,1})=(-1,-3)$. The chains $(0,1,2),(0,1),(0)$ have lengths $3,2,1$,
giving $6$.
\end{proof}

\subsection{Twisted affine Cartan matrices}

The same method applies to the twisted affine diagrams in
Table~\ref{tab:twisted-affine}.

\begin{proposition}\label{prop:twisted-mixed-bounds}
For the twisted affine Cartan matrices in Kac's Tables Aff~2 and Aff~3,
the chain theorems give \(\operatorname{ud}(C)\ge L\), where \(L\) is listed below.
\[
\setlength{\arraycolsep}{4pt}
\begin{array}{@{}c|c|c|c|c|c|c@{}}
 C & \mathrm{A}_{2\ell}^{(2)} & \mathrm{A}_{2\ell-1}^{(2)}
   & \mathrm{D}_3^{(2)} & \mathrm{D}_{\ell+1}^{(2)}
   & \mathrm{E}_6^{(2)} & \mathrm{D}_4^{(3)}\\
 & (\ell\ge1) & (\ell\ge3) & & (\ell\ge3) & & \\ \hline
 L & \ell^2+\ell+1 & \ell^2+2\ell-1 & 7 & \tfrac{\ell(\ell+3)}{2}
   & 18 & 6
\end{array}
\]
\end{proposition}
\begin{proof}
As above, unmarked lists denote $1$-chains and the superscript $[2]$ marks $2$-chains.
Sequences are in deletion order: delete the last vertex of a $1$-chain
or the first vertex of a $2$-chain.
We use the labelling of Table~\ref{tab:twisted-affine}; recall that an
arrow pointing towards the vertex $i$ on a multiple edge $\{i,j\}$ means
$|c_{i,j}|>1$ and $c_{j,i}=-1$.

\emph{$\mathrm{A}_{2\ell}^{(2)}$, $\ell\geq1$.} On the path $0-1-\cdots-\ell$ we have
$c_{j+1,j}=-1$ for all $0\le j<\ell$, and, for $\ell\ge2$,
$c_{\ell-1,\ell}=-2$. Hence $(\ell,\ell-1,\ldots,0)$ is a $1$-chain and
$(j,\ldots,\ell)$ is a $2$-chain for $1\le j\le\ell-1$. Use
\[
(\ell,\ell-1,\ldots,0),\quad(1,\ldots,\ell)^{[2]},\quad
(2,\ldots,\ell)^{[2]},\quad\ldots,\quad(\ell-1,\ell)^{[2]},\quad(\ell).
\]
Their lengths $\ell+1,2\ell-1,2\ell-3,\ldots,3,1$ sum to $\ell^2+\ell+1$;
the monomial is $x_0^{\ell+1}\prod_{j=1}^{\ell}x_j^{2(\ell-j)+1}$.
For $\ell=1$ this reads $(1,0),(1)$ and gives $3$.

\emph{$\mathrm{A}_{2\ell-1}^{(2)}$, $\ell\geq3$.} Attach leaves $0,1$ to $2$
and use the path $2-\cdots-\ell$, where $c_{\ell-1,\ell}=-2$ and
$c_{\ell,\ell-1}=-1$. Then $(0,2,\ldots,\ell)$, $(1,2,\ldots,\ell)$ and
$(j,\ldots,\ell)$, $2\le j\le\ell-1$, are $2$-chains. Use
\[
(0,2,\ldots,\ell)^{[2]},\quad(1,2,\ldots,\ell)^{[2]},\quad
(2,\ldots,\ell)^{[2]},\quad\ldots,\quad(\ell-1,\ell)^{[2]},\quad(\ell).
\]
The lengths $2\ell-1,2\ell-1,2\ell-3,\ldots,3,1$ sum to
$(2\ell-1)+(\ell-1)^2+(2\ell-1)=\ell^2+2\ell-1$; the monomial is
$x_0^{2\ell-1}x_1^{2\ell-1}\prod_{j=2}^{\ell}x_j^{2(\ell-j)+1}$.

\emph{$\mathrm{D}_{\ell+1}^{(2)}$.} On the path $0-1-\cdots-\ell$ we have
$c_{0,1}=c_{\ell,\ell-1}=-2$ and $c_{1,0}=c_{\ell-1,\ell}=-1$, so
$(0,1)$ and $(\ell,\ell-1)$ are $2$-chains, while
$(1,\ldots,j)$, $j\le\ell$, and $(\ell-1,\ldots,0)$ are $1$-chains.
For $\ell=2$, the sequence $(0,1)^{[2]},(2,1)^{[2]},(1)$ gives $3+3+1=7$,
with monomial $x_0^3x_2^3x_1$. For $\ell\ge3$, use
\[
(1,\ldots,\ell),\quad(\ell-1,\ldots,0),\quad
(1,\ldots,\ell-1),\quad\ldots,\quad(1,2),\quad(1).
\]
The lengths $\ell,\ell,\ell-1,\ldots,1$ sum to $\ell(\ell+3)/2$;
the monomial is $x_0^{\ell}\prod_{j=1}^{\ell}x_j^{j}$.

\emph{$\mathrm{E}_6^{(2)}$.} On $0-1-2-3-4$ we have $c_{2,3}=-2$ and $c_{3,2}=-1$.
Use $(0,1,2,3)^{[2]}$, $(1,2,3)^{[2]}$, $(2,3)^{[2]}$, $(4,3)$, $(4)$.
Their lengths $7,5,3,2,1$ sum to $18$, with monomial
$x_0^7x_1^5x_2^3x_3^2x_4$.

\emph{$\mathrm{D}_4^{(3)}$.} The diagram $0-1-2$ has Cartan entries
$(c_{1,2},c_{2,1})=(-3,-1)$.
The $1$-chains $(2,1,0),(2,1),(2)$ give $3+2+1=6$, with monomial
$x_0^3x_1^2x_2$.
\end{proof}

\begin{remark}
For $\mathrm{A}_2^{(2)}$ the bound $3$ is optimal by Theorem~\ref{thm:rank-two-ud}.
Exhaustive computations of the same kind as for $\mathrm{F}_4$ give
\(\operatorname{ud}(\mathrm{D}_3^{(2)})=7\) and \(\operatorname{ud}(\mathrm{D}_4^{(2)})=9\),
so the bounds for $\mathrm{D}_{\ell+1}^{(2)}$ are optimal for $\ell=2,3$.
In particular, the unimodular degree is not invariant under transposition
of the Cartan matrix: the transpose of $\mathrm{D}_4^{(2)}$ is $\mathrm{C}_3^{(1)}$, and
\(\operatorname{ud}(\mathrm{C}_3^{(1)})\ge10\) by Proposition~\ref{prop:affine-ud-lower}.
\end{remark}

\section{Modular upper bounds in finite and affine type}
\label{sec:modular-tables}

In this section we evaluate \(m_p(C)\)  and compare the resulting upper bound  \[M(C)=\min_{p\ {\rm prime}}m_p(C)\] for \(\operatorname{ud}(C)\) with the chain lower bounds.

\subsection{Finite type}
Let \(N=\ell(w_0)\) and put \(b(j)=2^{\lceil\log_2 j\rceil}\) for \(j\ge1\).
The following entries are values of \(m_p(C)\) at the indicated primes.
\[
\begin{array}[t]{c|c|c}
 C & p & m_p(C)\\ \hline
 \mathrm A_n & \text{any} & n(n+1)/2\\
 \mathrm C_n & \text{any} & n^2\\
 \mathrm B_n\ (n\ge3) & 2 & n(n-1)/2+b(n+1)-1\\
 \mathrm D_n\ (n\ge4) & 2 & n(n-1)/2+b(n)-1
\end{array}
\qquad\qquad
\begin{array}[t]{c|c|c}
 C & p & m_p(C)\\ \hline
 \mathrm E_6 & 3 & 28\\
 \mathrm E_7 & 2 & 46\\
 \mathrm E_8 & 2 & 60\\
 \mathrm F_4 & 3 & 16\\
 \mathrm G_2 & 2 & 3
\end{array}
\]
Indeed, Corollary~\ref{cor:cd-bound} gives
\(m_p(C)=N-\operatorname{cd}_p(G(C))\) for the simply connected form.
In types \(\mathrm A_n,\mathrm C_n\) the characteristic map reaches top
degree integrally. For the spin groups, the canonical \(2\)-dimension of
\(\mathrm{Spin}_{2n+1}\) is \(n(n+1)/2-b(n+1)+1\), and that of
\(\mathrm{Spin}_{2n}\) equals that of \(\mathrm{Spin}_{2n-1}\)
\cite{KM06,Ka06}. Subtraction from \(n^2\) and \(n(n-1)\), respectively,
gives the two spin rows. For \(\mathrm E_6,\mathrm E_7,\mathrm E_8,\mathrm F_4\),
subtract \(8,17,60,8\) from \(36,63,120,24\), respectively \cite{Za07}.
For \(\mathrm G_2\), the rank-two formula gives \(\iota_3=1\) and
\(\iota_4=2\); divisibility along the right weak order excludes every
length above three at \(p=2\). For comparison, the modular bound \(16\)
in type \(\mathrm F_4\) exceeds the exact unimodular degree \(11\).

\subsection{Computing the top degree}
Fix \(p\), and abbreviate \(R_p(C)_d\) to \(R_d\). Give each \(x_i\)
polynomial degree one. The reduced divided differences descend to \(R_p(C)\)
because they intertwine with the cohomological operators under \(\psi_p\).
For \(d\ge1\) the map
\[
 D_d:R_d\longrightarrow R_{d-1}^{\oplus n},\qquad
 f\longmapsto(\overline\partial_i f)_{i=1}^n
\]
is injective. Indeed, if the tuple vanishes, every length-\(d\)
composition vanishes on \(f\), by applying its rightmost factor first.
The Schubert expansion then gives \(f=0\) in \(R_d\).

Start with \(R_0=\mathbb F_p\) and basis \(1\). Given a monomial basis
of \(R_d\), form \(D_{d+1}(x_j B)\) for each basis monomial \(B\) and
each variable \(x_j\). Its \(i\)-th component is
\begin{equation}\label{eq:modular-tuples}
 \delta_{ij}B+
 \bigl(x_j-\delta_{ij}\overline{\pi(\alpha_i)}\bigr)
                 \overline\partial_i B.
\end{equation}
All products on the right use the already computed maps
\(x_j:R_{d-1}\to R_d\). Row reduction selects independent tuples and
expresses every candidate in their basis. By injectivity and generation
in degree one, the selected monomials form a basis of \(R_{d+1}\); the
coordinates just obtained are its multiplication tables from degree \(d\).
When the rank first becomes zero, \(m_p(C)=d\). Theorem~\ref{thm:finiteness}
ensures termination. Formula~\eqref{eq:modular-tuples} also applies when
a Cartan column becomes zero modulo \(p\), since it uses the integral
Leibniz rule before reduction.

At \(p=2\) this gives the following results. The left table lists the untwisted and the right table the twisted
affine types. The columns ``dim'' and ``max'' record the total dimension
\(\dim_{\mathbb F_2}R_2(C)\) and the largest graded dimension
\(\max_d\dim_{\mathbb F_2}R_2(C)_d\), as checks on the computation.
\[
\begin{array}[t]{c|r|r|r}
 C&m_2(C)&\text{dim}&\text{max}\\ \hline
 \mathrm A_1^{(1)}&2&4&2\\
 \mathrm B_3^{(1)}&9&96&19\\
 \mathrm F_4^{(1)}&24&2304&190\\
 \mathrm G_2^{(1)}&6&24&6
\end{array}
\qquad\qquad
\begin{array}[t]{c|r|r|r}
 C&m_2(C)&\text{dim}&\text{max}\\ \hline
 \mathrm A_2^{(2)}&4&8&2\\
 \mathrm D_3^{(2)}&7&32&7\\
 \mathrm D_4^{(2)}&9&96&19\\
 \mathrm E_6^{(2)}&36&9216&548\\
 \mathrm D_4^{(3)}&6&24&6
\end{array}
\]
For instance, \(\mathrm G_2^{(1)}\) and \(\mathrm D_4^{(3)}\) have the same
Cartan matrix modulo \(2\), so their entire rank computations coincide.
Appendix~\ref{app:modular-ruby} gives the input matrices and the implementation of binary row reduction. For \(\mathrm A_2^{(2)}\), Theorem~\ref{thm:imath-exact}
gives \(\iota_3=1,\ \iota_4=3\); hence \(m_3=3\), improving on \(m_2=4\).

\subsection{A uniform affine estimate}
For an indecomposable affine \(C\), let \(W_{\rm fin}\) be its finite
gradient Weyl group and let \(N\) be the length of its longest element.
Define
\[
 U(N)=N+q-1,\qquad
 q=\min\{p^a:\ p\text{ prime},\ a\ge1,\ p^a>N+1\}.
\]
\begin{proposition}\label{prop:uniform-affine-modular}
For every prime power \(p^a>N+1\), one has \(m_p(C)\le N+p^a-1\).
In particular \(M(C)\le U(N)\).
\end{proposition}
\begin{proof}
Let \(h=(h_i)\) be the primitive positive integer vector with \(h^t C=0\)
and let \(V\subset S_1\) be the kernel of the level map \(x_i\mapsto h_i\).
All projected simple roots lie in \(V\). As the \(h_i\) have gcd one,
choose \(t\in S_1\) of level one; then \(S=\operatorname{Sym}(V)[t]\).

On \(V_{\mathbb Q}\) the affine Weyl action factors through its finite
gradient reflection group: on level-zero weights a translation changes
a weight by a multiple of the null root, whose image under \(\pi\) is zero
\cite[Ch.~6]{Kac}. The rational coinvariant algebra of this finite Weyl
group has top degree \(N\) (its Hilbert series is
\(\sum_{w\in W_{\rm fin}}z^{\ell(w)}\)). Consequently, any homogeneous
\(f\in\operatorname{Sym}^d(V)\) with \(d>N\) is a rational sum of terms
\(I g\) with \(I\) a homogeneous invariant of positive degree.
Each restricted divided difference commutes with multiplication by \(I\).
A length-\(d\) composition therefore kills \(Ig\), since \(\deg g<d\).
Its value on \(f\) is an integer vanishing over \(\mathbb Q\), so it
vanishes modulo every prime. By the Schubert expansion the image of \(f\)
in \(R_p(C)\) is zero.

Now put \(q'=p^a>N+1\) and write \(t=\sum_i t_i x_i\). Reduction of the
integral divided difference, using Frobenius, gives
\[
 \overline\partial_i(t^{q'})
   =t_i^{q'}\,\overline{\pi(\alpha_i)}^{\,q'-1}.
\]
Indeed \((X^{q'}-Y^{q'})/(X-Y)\) reduces to
\((X-Y)^{q'-1}\) as a polynomial in \(X,Y\); the identity therefore
holds even for a zero reduced Cartan column. The right-hand side maps
to zero in \(R_p(C)\) by the level-zero argument, since \(q'-1>N\).
Injectivity of \(D_{q'}\) gives \(t^{q'}=0\) in this algebra. A surviving
monomial in \(V,t\) thus has \(V\)-degree at most \(N\) and \(t\)-degree
at most \(q'-1\), proving the estimate.
\end{proof}

\subsection{Comparison with the affine chain bounds}
The middle columns below are the lower bounds \(L\) from
Propositions~\ref{prop:affine-ud-lower} and~\ref{prop:twisted-mixed-bounds}.
The last columns record either an exact \(M(C)\) or an upper estimate for it.
\[
\setlength{\arraycolsep}{3pt}
\renewcommand{\arraystretch}{1.15}
\begin{array}[t]{l|c|l}
 C\text{ (untwisted)}&L&M(C)\\ \hline
 \mathrm A_1^{(1)}&2&=2\\
 \mathrm A_\ell^{(1)}\ (\ell\ge2)&\tfrac{\ell(\ell+3)}{2}&\le U\bigl(\tfrac{\ell(\ell+1)}{2}\bigr)\\
 \mathrm B_3^{(1)}&9&=9\\
 \mathrm B_\ell^{(1)}\ (\ell\ge4)&\tfrac{\ell(\ell+3)}{2}-1&\le U(\ell^2)\\
 \mathrm C_\ell^{(1)}\ (\ell\ge2)&\ell^2+1&\le U(\ell^2)\\
 \mathrm D_\ell^{(1)}\ (\ell\ge4)&\tfrac{(\ell-1)(\ell+4)}{2}&\le U(\ell(\ell-1))\\
 \mathrm E_6^{(1)}&24&\le76\\
 \mathrm E_7^{(1)}&33&\le129\\
 \mathrm E_8^{(1)}&43&\le244\\
 \mathrm F_4^{(1)}&15&\le24\\
 \mathrm G_2^{(1)}&6&=6
\end{array}
\qquad
\begin{array}[t]{l|c|l}
 C\text{ (twisted)}&L&M(C)\\ \hline
 \mathrm A_2^{(2)}&3&=3\\
 \mathrm A_{2\ell}^{(2)}\ (\ell\ge2)&\ell^2+\ell+1&\le U(\ell^2)\\
 \mathrm A_{2\ell-1}^{(2)}\ (\ell\ge3)&\ell^2+2\ell-1&\le U(\ell^2)\\
 \mathrm D_3^{(2)}&7&=7\\
 \mathrm D_4^{(2)}&9&=9\\
 \mathrm D_{\ell+1}^{(2)}\ (\ell\ge4)&\tfrac{\ell(\ell+3)}{2}&\le U(\ell^2)\\
 \mathrm E_6^{(2)}&18&\le36\\
 \mathrm D_4^{(3)}&6&=6
\end{array}
\]
For the untwisted types \(\mathrm E_6,\mathrm E_7,\mathrm E_8\), respectively, we use
\[
 (N,q)=(36,41),\quad (63,67),\quad (120,125).
\] For
\(\mathrm F_4^{(1)}\) and \(\mathrm E_6^{(2)}\) the upper estimates use
the computed \(m_2(C)\). In particular, comparing the two bounds gives
\[
 \operatorname{ud}(\mathrm B_3^{(1)})=9,\qquad
 \operatorname{ud}(\mathrm G_2^{(1)})=
 \operatorname{ud}(\mathrm D_4^{(3)})=6.
\]

\appendix
\section{Affine Dynkin diagrams}

Vertex is labelled $i$ for simple root $\alpha_i$.
\begin{table}[H]
\centering

\begin{tikzpicture}[
    scale=0.85,
    every node/.style={font=\small},
    vertex/.style={circle,draw,fill=white,
                   inner sep=0pt,minimum size=5pt},
    lbl/.style={align=center},
    >=Stealth
]


\node[lbl] at (-0.5,0) {$\mathrm{A}_1^{(1)}$};

\node[vertex] (a10) at (1,0) {};
\node[vertex] (a11) at (3,0) {};

\draw[<->,double,double distance=1.5pt]
    (a10)--(a11);

\node[below=3pt] at (a10) {$0$};
\node[below=3pt] at (a11) {$1$};

\node[lbl] at (-0.5,-2.7) {$\mathrm{A}_\ell^{(1)}$\\$(\ell\ge2)$};

\node[vertex] (a20) at (1,-2.7) {};
\node[vertex] (a21) at (2.2,-2.7) {};
\node[vertex] (a22) at (4.8,-2.7) {};
\node[vertex] (a23) at (6,-2.7) {};
\node[vertex] (a24) at (3.5,-1.3) {};

\draw (a20)--(a21);
\draw[dotted] (a21)--(a22);
\draw (a22)--(a23);
\draw (a20)--(a24)--(a23);

\node[below=3pt] at (a20) {$1$};
\node[below=3pt] at (a21) {$2$};
\node[below=3pt] at (a22) {$\ell{-}1$};
\node[below=3pt] at (a23) {$\ell$};
\node[above=3pt] at (a24) {$0$};

\node[lbl] at (-0.5,-5.2) {$\mathrm{B}_\ell^{(1)}$\\$(\ell\ge3)$};

\foreach \i in {0,...,5}
    \node[vertex] (b\i) at ({1+\i},-5.2) {};

\node[vertex] (bu) at (2,-4.4) {};

\draw (b0)--(b1)--(b2);
\draw[dotted] (b2)--(b3);
\draw (b3)--(b4);
\draw[double,double distance=1.3pt,->]
    (b4)--(b5);
\draw (bu)--(b1);

\node[below=3pt] at (b0) {$1$};
\node[below=3pt] at (b1) {$2$};
\node[below=3pt] at (b2) {$3$};
\node[below=3pt] at (b3) {$\ell{-}2$};
\node[below=3pt] at (b4) {$\ell{-}1$};
\node[below=3pt] at (b5) {$\ell$};
\node[right=3pt] at (bu) {$0$};

\node[lbl] at (-0.5,-7.4) {$\mathrm{C}_\ell^{(1)}$\\$(\ell\ge2)$};

\foreach \i in {0,...,5}
    \node[vertex] (c\i) at ({1+\i},-7.4) {};

\draw[double,double distance=1.3pt,->]
    (c0)--(c1);
\draw (c1)--(c2);
\draw[dotted] (c2)--(c3);
\draw (c3)--(c4);
\draw[double,double distance=1.3pt,<-]
    (c4)--(c5);

\node[below=3pt] at (c0) {$0$};
\node[below=3pt] at (c1) {$1$};
\node[below=3pt] at (c2) {$2$};
\node[below=3pt] at (c3) {$\ell{-}2$};
\node[below=3pt] at (c4) {$\ell{-}1$};
\node[below=3pt] at (c5) {$\ell$};

\node[lbl] at (-0.5,-9.9) {$\mathrm{D}_\ell^{(1)}$\\$(\ell\ge4)$};

\foreach \i in {0,...,5}
    \node[vertex] (d\i) at ({1+\i},-9.9) {};

\node[vertex] (du1) at (2,-9.1) {};
\node[vertex] (du2) at (5,-9.1) {};

\draw (d0)--(d1)--(d2);
\draw[dotted] (d2)--(d3);
\draw (d3)--(d4)--(d5);
\draw (du1)--(d1);
\draw (du2)--(d4);

\node[below=3pt] at (d0) {$1$};
\node[below=3pt] at (d1) {$2$};
\node[below=3pt] at (d2) {$3$};
\node[below=3pt] at (d3) {$\ell{-}3$};
\node[below=3pt] at (d4) {$\ell{-}2$};
\node[below=3pt] at (d5) {$\ell$};
\node[right=3pt] at (du1) {$0$};
\node[right=3pt] at (du2) {$\ell{-}1$};

\begin{scope}[shift={(8,0)}]

\node[lbl] at (-0.5,0) {$\mathrm{G}_2^{(1)}$};

\foreach \i in {0,1,2}
    \node[vertex] (g\i) at ({1+1.3*\i},0) {};

\draw (g0)--(g1);
\draw[triple,->] (g1)--(g2);

\node[below=3pt] at (g0) {$0$};
\node[below=3pt] at (g1) {$1$};
\node[below=3pt] at (g2) {$2$};

\node[lbl] at (-0.5,-2.2) {$\mathrm{F}_4^{(1)}$};

\foreach \i in {0,...,4}
    \node[vertex] (f\i) at ({1+1.2*\i},-2.2) {};

\draw (f0)--(f1)--(f2);
\draw[double,double distance=1.3pt,->]
    (f2)--(f3);
\draw (f3)--(f4);

\node[below=3pt] at (f0) {$0$};
\node[below=3pt] at (f1) {$1$};
\node[below=3pt] at (f2) {$2$};
\node[below=3pt] at (f3) {$3$};
\node[below=3pt] at (f4) {$4$};

\node[lbl] at (-0.5,-5.4) {$\mathrm{E}_6^{(1)}$};

\foreach \i in {0,...,4}
    \node[vertex] (e6\i) at ({1+1.2*\i},-5.4) {};

\node[vertex] (e6u1) at (3.4,-4.6) {};
\node[vertex] (e6u2) at (3.4,-3.8) {};

\draw (e60)--(e61)--(e62)--(e63)--(e64);
\draw (e62)--(e6u1)--(e6u2);

\node[below=3pt] at (e60) {$1$};
\node[below=3pt] at (e61) {$2$};
\node[below=3pt] at (e62) {$3$};
\node[below=3pt] at (e63) {$4$};
\node[below=3pt] at (e64) {$5$};
\node[right=3pt] at (e6u1) {$6$};
\node[right=3pt] at (e6u2) {$0$};

\node[lbl] at (-0.5,-7.7) {$\mathrm{E}_7^{(1)}$};

\foreach \i in {0,...,6}
    \node[vertex] (e7\i) at ({1+0.95*\i},-7.7) {};

\node[vertex] (e7u) at (3.85,-6.9) {};

\foreach \i in {0,...,5}
    \pgfmathtruncatemacro{\j}{\i+1}
    \draw (e7\i)--(e7\j);

\draw (e73)--(e7u);

\node[below=3pt] at (e70) {$0$};
\node[below=3pt] at (e71) {$1$};
\node[below=3pt] at (e72) {$2$};
\node[below=3pt] at (e73) {$3$};
\node[below=3pt] at (e74) {$4$};
\node[below=3pt] at (e75) {$5$};
\node[below=3pt] at (e76) {$6$};
\node[right=3pt] at (e7u) {$7$};

\node[lbl] at (-0.5,-10.0) {$\mathrm{E}_8^{(1)}$};

\foreach \i in {0,...,7}
    \node[vertex] (e8\i) at ({1+0.85*\i},-10.0) {};

\node[vertex] (e8u) at (5.25,-9.2) {};

\foreach \i in {0,...,6}
    \pgfmathtruncatemacro{\j}{\i+1}
    \draw (e8\i)--(e8\j);

\draw (e85)--(e8u);

\node[below=3pt] at (e80) {$0$};
\node[below=3pt] at (e81) {$1$};
\node[below=3pt] at (e82) {$2$};
\node[below=3pt] at (e83) {$3$};
\node[below=3pt] at (e84) {$4$};
\node[below=3pt] at (e85) {$5$};
\node[below=3pt] at (e86) {$6$};
\node[below=3pt] at (e87) {$7$};
\node[right=3pt] at (e8u) {$8$};

\end{scope}
\end{tikzpicture}
\caption{Untwisted affine Dynkin diagrams  (Kac's Table Aff 1).}
\label{tab:aff1}
\end{table}


\begin{table}[htbp]
\centering
\begin{tikzpicture}[
    scale=0.85,
    vertex/.style={
        circle,
        draw,
        fill=white,
        inner sep=0pt,
        minimum size=5pt
    },
    lbl/.style={align=center},
    >=Stealth,
    every node/.style={font=\small}
]



\node[lbl] at (-0.5,0) {$\mathrm{A}_2^{(2)}$};

\node[vertex] (a20) at (1,0) {};
\node[vertex] (a21) at (3,0) {};

\foreach \offset in {-3,-1,1,3}
    \draw ([yshift=\offset pt]a21.west) --
          ([yshift=\offset pt]a20.east);
\path[-{Stealth[length=7.5pt,width=9pt]},draw,shorten <=1pt]
    ([xshift=9pt]a20.east) -- (a20.east);

\node[below=3pt] at (a20) {$0$};
\node[below=3pt] at (a21) {$1$};


\node[lbl] at (-0.5,-2) {$\mathrm{A}_{2\ell}^{(2)}$\\$(\ell\ge2)$};

\foreach \i in {0,...,4}
    \node[vertex] (ae\i) at ({1+1.2*\i},-2) {};

\draw[double,double distance=1.4pt,->]
    (ae1)--(ae0);

\draw (ae1)--(ae2);
\draw[dotted] (ae2)--(ae3);

\draw[double,double distance=1.4pt,->]
    (ae4)--(ae3);

\node[below=3pt] at (ae0) {$0$};
\node[below=3pt] at (ae1) {$1$};
\node[below=3pt] at (ae2) {$2$};
\node[below=3pt] at (ae3) {$\ell{-}1$};
\node[below=3pt] at (ae4) {$\ell$};


\node[lbl] at (-0.5,-4) {$\mathrm{A}_{2\ell-1}^{(2)}$\\$(\ell\ge3)$};

\foreach \i in {0,...,5}
    \node[vertex] (ao\i) at ({1+\i},-4) {};

\node[vertex] (aou) at (2,-3.1) {};

\draw (ao0)--(ao1);
\draw (aou)--(ao1);

\draw (ao1)--(ao2);
\draw[dotted] (ao2)--(ao3);
\draw (ao3)--(ao4);

\draw[double,double distance=1.4pt,->]
    (ao5)--(ao4);

\node[right=3pt] at (aou) {$1$};

\node[below=3pt] at (ao0) {$0$};
\node[below=3pt] at (ao1) {$2$};
\node[below=3pt] at (ao2) {$3$};
\node[below=3pt] at (ao3) {$\ell{-}2$};
\node[below=3pt] at (ao4) {$\ell{-}1$};
\node[below=3pt] at (ao5) {$\ell$};

\begin{scope}[shift={(8,0)}]


\node[lbl] at (-0.5,0) {$\mathrm{D}_{\ell+1}^{(2)}$\\$(\ell\ge2)$};

\foreach \i in {0,...,4}
    \node[vertex] (dt\i) at ({1+1.2*\i},0) {};

\draw[double,double distance=1.4pt,->]
    (dt1)--(dt0);

\draw (dt1)--(dt2);
\draw[dotted] (dt2)--(dt3);

\draw[double,double distance=1.4pt,->]
    (dt3)--(dt4);

\node[below=3pt] at (dt0) {$0$};
\node[below=3pt] at (dt1) {$1$};
\node[below=3pt] at (dt2) {$2$};
\node[below=3pt] at (dt3) {$\ell{-}1$};
\node[below=3pt] at (dt4) {$\ell$};


\node[lbl] at (-0.5,-2) {$\mathrm{E}_6^{(2)}$};

\foreach \i in {0,...,4}
    \node[vertex] (et\i) at ({1+1.2*\i},-2) {};

\draw (et0)--(et1)--(et2);

\draw[double,double distance=1.4pt,->]
    (et3)--(et2);

\draw (et3)--(et4);

\foreach \i in {0,...,4}
    \node[below=3pt] at (et\i) {$\i$};


\node[lbl] at (-0.5,-4) {$\mathrm{D}_4^{(3)}$};

\foreach \i in {0,...,2}
    \node[vertex] (d4\i) at ({1+1.5*\i},-4) {};

\draw (d40)--(d41);

\draw[->] (d42)--(d41);
\draw[shorten <=1.6pt,shorten >=1.6pt] ([yshift=2pt]d42.center) --
      ([yshift=2pt]d41.center);
\draw[shorten <=1.6pt,shorten >=1.6pt] ([yshift=-2pt]d42.center) --
      ([yshift=-2pt]d41.center);

\node[below=3pt] at (d40) {$0$};
\node[below=3pt] at (d41) {$1$};
\node[below=3pt] at (d42) {$2$};

\end{scope}
\end{tikzpicture}
\caption{Twisted affine Dynkin diagrams (Kac's Tables Aff 2 and Aff 3).}
\label{tab:twisted-affine}
\end{table}

\section{Ruby code for the affine modular bounds}\label{app:modular-ruby}
For each affine type the program prints its label, \(m_2(C)\), the total
dimension of \(R_2(C)\), and the largest dimension of a graded component.
It checks the symmetry of the Hilbert function and computes \(U(N)\) for
the three untwisted exceptional \(\mathrm E\)-types in Section~\ref{sec:modular-tables}.
\begin{lstlisting}
# Odd entries in each Cartan column, using the paper's affine labels.
cases = {
  "A1(1)" => [[], []],
  "A2(2)" => [[1], []],
  "B3(1)" => [[2], [2], [0,1], [2]],
  "F4(1)" => [[1], [0,2], [1], [2,4], [3]],
  "G2(1)" => [[1], [0,2], [1]],
  "D3(2)" => [[1], [], [1]],
  "D4(2)" => [[1], [2], [1], [2]],
  "E6(2)" => [[1], [0,2], [1,3], [4], [3]],
  "D4(3)" => [[1], [0,2], [1]]
}

# Apply a linear map whose columns are binary coordinate vectors.
def apply(columns, vector)
  result = 0
  until vector.zero?
    bit = vector & -vector
    result ^= columns.fetch(bit.bit_length - 1)
    vector ^= bit
  end
  result
end

def hilbert_ranks(odd)
  n = odd.length
  derivatives = [Array.new(n, 0)] # tuple for the unit in degree zero
  multiply = Array.new(n) { [] }
  ranks = []
  loop do
    width = derivatives.length
    ranks << width
    pivots = {}
    basis = []
    products = Array.new(n) { [] }
    n.times do |j|
      derivatives.each_with_index do |db, k|
        tuple = db.each_with_index.map do |part, i|
          v = apply(multiply[j], part)
          if i == j
            v ^= 1 << k
            odd[i].each { |h| v ^= apply(multiply[h], part) }
          end
          v
        end
        # Encode the direct sum in consecutive blocks of width bits.
        row = tuple.reverse.inject(0) { |acc, v| (acc << width) | v }
        coords = 0
        until row.zero?
          key = row.bit_length
          if pivots.key?(key)
            pivot, combination = pivots.fetch(key)
            row ^= pivot
            coords ^= combination
          else
            unit = 1 << basis.length
            basis << tuple
            pivots[key] = [row, coords ^ unit]
            coords = unit
            break
          end
        end
        products[j] << coords
      end
    end
    return ranks if basis.empty?
    derivatives, multiply = basis, products
  end
end

cases.each do |name, odd|
  ranks = hilbert_ranks(odd)
  raise "duality check: #{name}" unless ranks == ranks.reverse
  puts [name, ranks.length - 1, ranks.sum, ranks.max].join("  ")
end
# Verify the three numerical uniform bounds by prime factorization.
require 'prime'
[36, 63, 120].each do |n|
  q = n + 2
  q += 1 until q.prime_division.size == 1
  puts "N=#{n}  q=#{q}  U=#{n + q - 1}"
end
\end{lstlisting}

\end{document}